\PassOptionsToPackage{hyphens}{url}
\documentclass[12pt]{amsart}
\usepackage{amsmath,amssymb,amsthm,microtype}
\usepackage[bookmarksnumbered,hidelinks]{hyperref}
\hypersetup{pdftitle={Asymptotic Analysis of a Double Phase Equation with Logarithmic Nonlinearity},
pdfauthor={Belgacem Tikialine, Abdelkarim Kelleche, Ahmed Hamidat, Tedjani Hadj Ammar}}
\newtheorem{theorem}{Theorem}[section]
\newtheorem{lemma}[theorem]{Lemma}
\newtheorem{proposition}[theorem]{Proposition}
\newtheorem{corollary}[theorem]{Corollary}
\newcommand{\eps}{\varepsilon}
\newcommand{\R}{\mathbb R}
\newcommand{\DOI}[1]{\href{https://doi.org/#1}{\nolinkurl{#1}}}
\numberwithin{equation}{section}
\allowdisplaybreaks[2]
\begin{document}
\pdfbookmark[1]{Abstract}{abstracttext}
\title[Asymptotic analysis of a double phase equation]{Asymptotic Analysis of a Double Phase Equation with Logarithmic Nonlinearity}
\author[B. Tikialine]{Belgacem Tikialine}
\thanks{Belgacem Tikialine (corresponding author). Smart Grids and Renewable Energies Laboratory, Department of Mathematics, Faculty of Exact Sciences, Tahri Mohamed University of Bechar, Bechar 08000, Algeria. \href{mailto:tikialine.belgacem@univ-bechar.dz}{tikialine.belgacem@univ-bechar.dz}.}
\author[A. Kelleche]{Abdelkarim Kelleche}
\thanks{Abdelkarim Kelleche. Department of Mathematics, Djilali Bounaama University of Khemis Miliana, Khemis Miliana 44225, Algeria. \href{mailto:a.kelleche@univ-dbkm.dz}{a.kelleche@univ-dbkm.dz}.}
\author[A. Hamidat]{Ahmed Hamidat}
\thanks{Ahmed Hamidat. Universit\'e Ziane Achour de Djelfa, Djelfa, Algeria.\newline \href{mailto:hamidat-ahmed@univ-eloued.dz}{hamidat-ahmed@univ-eloued.dz}.}
\author[T. Hadj Ammar]{Tedjani Hadj Ammar}
\thanks{Tedjani Hadj Ammar. Department of Mathematics, Echahid Hamma Lakhdar University of El Oued, El Oued 39000, Algeria. \href{mailto:hadjammar-tedjani@univ-eloued.dz}{hadjammar-tedjani@univ-eloued.dz}.}
\date{}
\subjclass[2020]{Primary 34E15; Secondary 34B18, 35J70, 49J45}
\keywords{double phase equation, logarithmic absorption, singular perturbation, degenerate weight, interface energy}
\begin{abstract}
We study a one-dimensional double phase equation with gradient powers $2\le p<q$, coefficients $\varepsilon$ and $|x|^a$, and absorption $|u|^{q-2}u\log(1+u^2)$. The endpoint values are equal in magnitude and opposite in sign. We prove existence and uniqueness and determine the flux through the origin as $\varepsilon$ tends to zero. At $a=q-1$ the flux decays like $|\log\varepsilon|^{1-q}$, while the limiting solution has a jump. By integrating the inverse flux law, we obtain one asymptotic formula for every path $a\to q-1$, including paths that cross the threshold infinitely often. For fixed $q-1<a<q$ the flux follows a power law. At $a=q$ the jump disappears and a logarithmic factor modifies the power law. The estimates hold uniformly as the prescribed central value ranges from zero to the free trace. We use them to compute the energy required for continuity and the share of each diffusion term in that energy.
\end{abstract}
\maketitle

\section{Introduction}\label{intro}

In this paper, we consider the following one-dimensional double phase
problem with logarithmic absorption
\begin{equation}\label{bvp}
\begin{cases}
-\big(\eps |v'|^{p-2}v'+|x|^a|v'|^{q-2}v'\big)'
       +f(v)=0, & -1<x<1,\\
 v(-1)=-A,\qquad v(1)=A,
\end{cases}
\end{equation}
where $A>0$, $2\le p<q$, $0<\eps<1$, $a=a_\eps>0$ and
\begin{equation}\label{force}
 f(z)=|z|^{q-2}z\log(1+z^2),\qquad F(z)=\int_0^z f(t)\,dt .
\end{equation}
Our main purpose is to determine the flux at the origin and the
energy required to maintain continuity there as $\eps$ tends to zero.

For each $\eps>0$, the solution of \eqref{bvp} minimizes the following
functional among functions with the prescribed boundary values
\begin{equation}\label{action}
 \mathcal E_\eps(v)=\int_{-1}^1
 \left(\frac{\eps}{p}|v'|^p+\frac{|x|^a}{q}|v'|^q+F(v)\right)\,dx .
\end{equation}
For fixed $\eps>0$, the first term in \eqref{action} controls
the $L^p$ norm of the derivative.
As $\eps$ tends to zero, the remaining gradient term still controls
the derivative away from the origin, but its weight vanishes at zero.
Thus the limit of the continuous odd solutions may have distinct
one-sided traces at the origin.

Integrals with different growth rates arise in the work of
Zhikov~\cite{Z} on variational problems in heterogeneous media.
Colombo and Mingione~\cite{CM} and Baroni, Colombo and
Mingione~\cite{BCM} developed a regularity theory in which the gap
between the two exponents interacts with the regularity of the
coefficient. Here, normalizing the $p$-term in \eqref{action} gives
the weight $|x|^a/\eps$ in the $q$-term. Its supremum tends to
infinity as $\eps\downarrow0$.
To obtain estimates uniform in $\eps$, we use the equation satisfied
by the flux on each half-interval.

On an interval, Son and Sim~\cite{SS} studied positive solutions for
two weighted powers under homogeneous Dirichlet conditions. Sim and
Son~\cite{SS2} also treated singular problems in which the two
weights can vanish simultaneously. More recently, Sim, Son and
Yang~\cite{SSY} derived Lyapunov-type inequalities that describe how
the weight and the coefficient restrict solvability. In \eqref{bvp} the endpoint values
are fixed and have opposite signs. The behavior at the origin
depends on the competition between the two gradient terms in a
neighborhood whose size varies with $\eps$.

Put $P=p-1$ and $Q=q-1$. The role of $a$ can be seen by considering
first the reduced equation $x^a(u')^Q=j$ on $(0,1)$ with constant
flux $j>0$. Integration gives
\begin{equation}\label{test}
 u(1)-u(r)=j^{1/Q}\int_r^1 x^{-a/Q}\,dx,\qquad 0<r<1.
\end{equation}
The integral in \eqref{test} remains bounded as $r\downarrow0$ if
and only if $a<Q$. At $a=Q$ it equals $\log(1/r)$. In \eqref{bvp} the
absorption makes the flux depend on $x$, and the term
$\eps |v'|^{p-2}v'$ can no longer be neglected near zero.

The logarithm in \eqref{bvp} acts on the solution itself.
Zhang and R\u{a}dulescu~\cite{ZR} investigated the combined effects of
reaction and absorption in anisotropic double phase problems. In the
logarithmic double phase operator considered by Vetro and
Winkert~\cite{VW}, a logarithm modifies the gradient growth.
Su, Carlos and Sousa~\cite{Su} studied multiplicity in a variable
exponent problem with concave and logarithmic terms. A logarithmic
source of the form $z\log|z|$ also occurs in the moving beam studied
by Tikialine, Kelleche and Hadj Ammar~\cite{TKA}. That function changes
sign on the positive axis. In \eqref{force}, $f$ is increasing and
\begin{equation}\label{smallf}
 0\le f(z)\le z^{Q+2}\quad(z\ge0),\qquad
 \lim_{z\downarrow0}\frac{f(z)}{z^{Q+2}}=1 .
\end{equation}
The monotonicity of $f$ allows us to compare solutions with different
values at the origin. The expansion in \eqref{smallf} enters the
estimate of the central value when $a=q$.

The possibility of a jump at an interior degeneracy is closely related
to weighted capacity. Bj\"orn, Bj\"orn and Lehrb\"ack~\cite{BBL}
obtained sharp capacity estimates for weighted annuli.
Bo{\l}botowski~\cite{Bol} described the admissibility of jumps at
critical points of one-dimensional weights, including power weights.
Chiad\`o Piat, De Cicco and Melchor Hernandez~\cite{CDM} derived a
relaxation formula for one-dimensional degenerate energies with a
single growth exponent. A related distinction between weak and strong
degeneracy occurs in the parabolic control problem of Cannarsa,
Ferretti and Martinez~\cite{CFM}. For \eqref{action}, the admissibility of a jump in
the limit leaves undetermined the leading term of the energy needed
to join the two halves for small positive $\eps$.

To measure this cost, let $E_\eps(d)$ be the minimum of the integral
in \eqref{action} over $(0,1)$ subject to $u(0)=d$ and $u(1)=A$.
If the endpoint at zero is left free,
the corresponding minimizer has a trace $B_\eps$ there and its flux
at zero vanishes. Denote by $J_\eps(d)$ the flux at zero for the
prescribed trace $d$. By oddness of the solution of \eqref{bvp} and
the identity $E_\eps'(d)=-J_\eps(d)$ established in Section~\ref{var},
the additional energy required for continuity is
\begin{equation}\label{introCost}
  2\{E_\eps(0)-E_\eps(B_\eps)\}
       =2\int_0^{B_\eps} J_\eps(t)\,dt .
\end{equation}
To evaluate \eqref{introCost}, we estimate $J_\eps(d)$ uniformly
for $0\le d\le B_\eps$. The main step is to approximate the difference
of the derivatives of the two minimizers by the nonnegative root $K$
of $\eps K^P+x^aK^Q=J_\eps(d)$.

For fixed $a$, the central flux of the odd solution tends to zero
when $a\ge q-1$, whereas a jump persists in the limiting solution
for $q-1\le a<q$. The second threshold follows from the equation
for the free minimizer. If its limiting trace is positive, the
limiting flux grows linearly from zero and the derivative of the
limiting state is of order $x^{(1-a)/Q}$. This power is integrable
at the origin precisely when $a<q$.

At $a=q-1$ the flux is of order $|\log\eps|^{1-q}$. We obtain a
single asymptotic formula valid also when $a_\eps$ approaches $q-1$
from either side or crosses it infinitely often. For fixed
$q-1<a<q$ the flux decays as a power of $\eps$. At $a=q$ the
vanishing of the free trace introduces an additional logarithmic
factor. Finally, by estimating the energy relative to the free
minimizer, we determine the fraction of the leading cost in
\eqref{introCost} contributed by each gradient term.

In Section~\ref{var} we prove existence and uniqueness and establish
a comparison estimate for the two minimizers. Section~\ref{lim} deals
with the limiting problem, the asymptotic behavior of the flux and
the profiles near the origin. In Section~\ref{cost} we determine the
contribution of each gradient term to the energy in \eqref{introCost}
and study the effect of a spring at the origin.

\section{Existence and uniqueness}\label{var}

On $I=(0,1)$ put
\[
 X_a=\{u\in W^{1,p}(I):x^{a/q}u'\in L^q(I)\},\qquad
 \|u\|_{X_a}=\|u\|_{W^{1,p}}+\|x^{a/q}u'\|_q .
\]
On $(-1,1)$ we use the analogous space with weight $|x|^{a/q}$.
The notation $u_{\eps,d}$ refers to the problem with prescribed
traces $d,A$, and $w_\eps$ denotes the solution with free left
endpoint. We write $B_\eps=w_\eps(0)$. The flux of any half-interval
state $u$ is
\begin{equation}\label{Hdef}
 H_u=\eps |u'|^{p-2}u'+x^a|u'|^{q-2}u'.
\end{equation}
A weak solution belongs to the indicated space, takes the prescribed
endpoint values and satisfies
\begin{equation}\label{weak}
 \int_0^1 \big(H_u\psi'+f(u)\psi\big)\,dx=0
\end{equation}
for all $\psi\in X_a$ vanishing at the prescribed endpoints.
The definition on $(-1,1)$ uses $|x|^a$ and tests vanishing at $\pm1$.

\begin{theorem}\label{exist}
For each $\eps>0$ and $a>0$, the full problem \eqref{bvp} and the free
half-interval problem have unique weak solutions. The same holds for
the half-interval problem with any prescribed trace $d\in\R$. These are the corresponding minimizers. They are $C^1$
up to the endpoints and their fluxes are $C^1$. The full solution
$v_\eps$ is the odd extension of $u_{\eps,0}$. Moreover,
$H_{w_\eps}(0)=0$ and $0<B_\eps<A$. The map
$d\mapsto u_{\eps,d}$ is continuous into $C^1[0,1]$, and
\begin{equation}\label{Eder}
 E_\eps\in C^1(\R),\qquad E_\eps'(d)=-J_\eps(d),
 \qquad J_\eps(d)=H_{u_{\eps,d}}(0).
\end{equation}
\end{theorem}
\begin{proof}
The graph of the map $u\mapsto x^{a/q}u'$ is closed in
$W^{1,p}\times L^q$. To identify a limit of weighted derivatives,
one may first test on compact subintervals of $I$. Thus $X_a$ is
reflexive. We use the absolutely continuous representatives of
one-dimensional Sobolev functions~\cite{Br}. For $u(1)=A$,
\[
 \|u\|_\infty\le A+\|u'\|_p,\qquad
 |u(x)-u(y)|\le\|u'\|_p|x-y|^{1-1/p}.
\]
The affine functions with prescribed traces are admissible. A
minimizing sequence is bounded in $X_a$ since $\eps>0$ and $F\ge0$.
A subsequence converges weakly in $X_a$ and uniformly on $[0,1]$.
The potential term converges, and weak lower semicontinuity of both
gradient terms proves attainment. This argument also applies across
zero, by identifying the weighted derivative on each open half and
using the full $W^{1,p}$ bound.

For $z\ne0$ one has
\[
 f'(z)= Q|z|^{Q-1}\log(1+z^2)+\frac{2|z|^{Q+1}}{1+z^2},
 \qquad f'(0)=0.
\]
The potential is convex and even. The strictly convex derivative
energy and the right endpoint condition give uniqueness. The first
variation exists by H\"older's inequality and the uniform bounds for
the state and each test function. Convexity makes \eqref{weak}
sufficient for minimality. Reflection followed by a change of sign
preserves \eqref{action} and its endpoint data. Uniqueness therefore
gives oddness. The positive restriction minimizes the integral on
$I$ with trace zero, since an improvement could be extended oddly.

Weighted H\"older estimates give $H_u\in L^1$, while \eqref{weak}
implies $H_u'=f(u)$ in distributions. Hence $H_u$ has a $C^1$
representative. The function of $u'$ in \eqref{Hdef} is strictly
increasing onto $\R$ with a jointly continuous inverse in $x$ and
the flux. In fact the bound $|u'|\le(|H_u|/\eps)^{1/P}$ gives local
boundedness of the inverse, and strict monotonicity identifies every
limit. This proves the stated regularity, also at $x=0$.

Integration by parts with arbitrary $\psi(0)$ in the free problem
gives $H_{w_\eps}(0)=0$. Truncation to $[0,A]$ decreases the
energy whenever the free state or a state with $0\le d\le A$
leaves this interval. In particular $w_\eps$ is nonnegative, so
$H_{w_\eps}$ is nondecreasing and $w_\eps'\ge0$. Since
$H_{w_\eps}(x)\le x f(w_\eps(x))$, we get
\[
 0\le w_\eps'(x)
 \le \eps^{-1/P}x^{1/P} w_\eps(x)^{(Q+2)/P}
 \le C_{\eps,A} x^{1/P}w_\eps(x).
\]
Integration with an integrating factor and $w_\eps(1)=A$ give
$B_\eps>0$. The flux derivative is then positive, so $B_\eps<A$.

If $d_n\to d$, use $u_{\eps,d}+(d_n-d)(1-x)$ as competitors.
Their energies tend to $E_\eps(d)$ by norm convergence in $X_a$.
The compactness argument above and uniqueness give uniform convergence
of the minimizers. Their fluxes have bounded $L^1$ norms and uniformly
bounded derivatives. Each subsequence thus has a further subsequence
converging uniformly in flux and, by inversion, in the derivative
of the state. The limiting state determines that flux uniquely.
This proves continuity of the solution map into $C^1[0,1]$.

Finally, apply the supporting plane inequality at $u_{\eps,d}$ to
the competitor $u_{\eps,e}$ and integrate by parts. Only the left
endpoint contributes, giving
\[
 E_\eps(e)\ge E_\eps(d)-J_\eps(d)(e-d).
\]
Interchange $d$ and $e$ and use continuity of $J_\eps$ to obtain
\eqref{Eder}. Integrating \eqref{Eder} proves \eqref{introCost}.
\end{proof}

For $x,z\ge0$, let $K_\eps(x,z)$ be the nonnegative root of
\begin{equation}\label{K}
 \eps K_\eps(x,z)^P+x^a K_\eps(x,z)^Q=z .
\end{equation}
For $x>0$,
\begin{equation}\label{Kbound}
 K_\eps(x,z)\le \min\{(z/\eps)^{1/P},z^{1/Q}x^{-a/Q}\}.
\end{equation}
Since $P,Q\ge1$, each of the two powers in \eqref{K} is
superadditive on $[0,\infty)$. Inversion therefore gives
$K_\eps(x,z+y)\le K_\eps(x,z)+K_\eps(x,y)$ for $y,z\ge0$.

\begin{lemma}\label{comparison}
Let $0\le d\le B_\eps$, $u=u_{\eps,d}$, $w=w_\eps$ and
$J=J_\eps(d)$. Then $u\le w$ and
\begin{equation}\label{maincompare}
 0\le H_u-H_w\le J,\qquad
 0\le u'-w'\le K_\eps(x,J)\le u'.
\end{equation}
In particular $J>0$ for $d<B_\eps$ and $J_\eps(B_\eps)=0$.
For every $0<r\le1$ we have
\begin{align}
 0&\le \int_0^1 K_\eps(x,J)\,dx-(B_\eps-d)\notag\\
   &\le w_\eps(r)-B_\eps+\int_r^1K_\eps(x,J)\,dx .\label{match}
\end{align}
\end{lemma}
\begin{proof}
Test the difference of the equations by $(u-w)^+$, which vanishes at
both endpoints. Monotonicity gives $u\le w$. Therefore
$(H_u-H_w)'=f(u)-f(w)\le0$. If the flux difference were negative
anywhere, $u'-w'$ would be negative on a final interval, contradicting
$u\le w$ and $u(1)=w(1)$. Its value at zero is $J$. This proves
the first inequality in \eqref{maincompare}. Subadditivity gives
$u'\le w'+K_\eps(x,J)$, and $H_u(x)\ge J$ gives the last inequality.
Integrating $u'-w'$ gives $B_\eps-d$ and proves the strict assertion
for $d<B_\eps$. For $d=B_\eps$ uniqueness gives $u=w$. Finally,
$K_\eps(x,J)-(u'-w')$ lies between zero and
$\min\{w',K_\eps(x,J)\}$. Splitting its integral at $r$ gives
\eqref{match}.
\end{proof}

\section{Asymptotic behavior}\label{lim}

We first let $a=a_\eps\to a_*\in(0,\infty)$. All limits in $\eps$
are taken as $\eps\downarrow0$. Uniformity in $d$ refers to the
entire interval $0\le d\le B_\eps$, unless specified otherwise.

\begin{theorem}\label{outer}
If $a_*\ge Q$, then $J_\eps(d)\to0$ uniformly. The solutions
$u_{\eps,d}$ converge uniformly in $d$ in $C^1[r,1]$ for each
$0<r<1$ to the unique bounded, nonnegative, nondecreasing solution
$U\in C^1((0,1])$ of
\begin{equation}\label{U}
 x^{a_*}U'(x)^Q=\int_0^x f(U(y))\,dy,\qquad U(1)=A .
\end{equation}
Moreover, $B_\eps\to B=U(0+)$, with $B>0$ for $Q\le a_*<q$
and $B=0$ for $a_*\ge q$. In the latter case the convergence of
the states is uniform up to zero.

If $0<a_*<Q$, the solutions $u_{\eps,0}$ converge uniformly to a
continuous state with traces $0,A$, and $J_\eps(0)$ has a strictly
positive limit.
\end{theorem}
\begin{proof}
For all admissible traces,
$A\ge\int_0^1K_\eps(x,J_\eps(d))\,dx\ge K_\eps(1,J_\eps(d))$.
Thus $J_\eps(d)\le \eps A^P+A^Q$. Since $0\le H_u'\le f(A)$, the
fluxes are bounded and equicontinuous. On $[r,1]$ the derivatives
of the states are bounded by \eqref{Kbound}. Along any sequence
we can extract uniform limits of the fluxes on $[0,1]$ and locally
uniform limits of the states on $(0,1]$. If the limiting central
flux is $J_*$, dominated convergence gives
\[
 H_0(x)=J_*+\int_0^x f(U(y))\,dy .
\]
On $[r,1]$ we have $(u')^Q=x^{-a}(H_u-\eps(u')^P)\to x^{-a_*}H_0$
uniformly. Taking the nonnegative root proves local $C^1$ convergence.

Suppose first that $a_*\ge Q$. If $J_*>0$, then for any fixed
$0<j<J_*$, Fatou's lemma and \eqref{maincompare} would give
\[
 A\ge\liminf_{\eps\to0}\int_0^1K_\eps(x,j)\,dx
   \ge j^{1/Q}\int_0^1x^{-a_*/Q}\,dx=\infty
\]
along this subsequence. This proves \eqref{U}. For two possible
limits $U_1,U_2$, let $h_i=x^{a_*}(U_i')^Q$. Integration by parts
gives
\begin{align*}
 &\int_r^1(h_1-h_2)(U_1'-U_2')\,dx\\
 &\quad+\int_r^1(f(U_1)-f(U_2))(U_1-U_2)\,dx
 =-(h_1-h_2)(r)(U_1-U_2)(r).
\end{align*}
The right side is bounded in modulus by $2Ar f(A)$. Both integrands
are nonnegative, so $r\downarrow0$ proves uniqueness. The same
argument applies to any two solutions in the indicated class. Since
the sequences of traces were arbitrary, convergence is uniform in $d$.

By monotonicity the trace $B$ exists. For the free solution we have
\begin{equation}\label{freebd}
 0\le w_\eps'(x)\le x^{(1-a)/Q}f(w_\eps(x))^{1/Q}.
\end{equation}
If $a_*<q$, fix $\bar a\in(a_*,q)$. For all sufficiently small
$\eps$, $0\le w_\eps(r)-B_\eps\le C r^{(q-\bar a)/Q}$.
Taking the limit first at fixed $r$ and then at zero gives
$B_\eps\to B$. By \eqref{U},
\[
 U'(x)\le [\log(1+A^2)]^{1/Q}x^{(1-a_*)/Q} U(x).
\]
The coefficient is integrable, so $B>0$ by the integrating factor
inequality. If $a_*\ge q$ and $B>0$, \eqref{U} would instead imply
$U'(x)\ge f(B)^{1/Q}x^{(1-a_*)/Q}$, contradicting boundedness.
Hence $B=0$. For $0\le x\le r$, $0\le u_{\eps,d}(x)\le w_\eps(r)$.
This gives both $B_\eps\to0$ and uniform convergence up to zero.

Finally, for $a_*<Q$ choose $\bar a\in(a_*,Q)$. The bound on the
flux yields $0\le u_{\eps,0}'\le C x^{-\bar a/Q}$, so the limit
has trace zero and the convergence is uniform. The preceding
uniqueness argument still works, since now the difference of the
states at $r$ tends to zero and their fluxes are bounded. The limiting
state determines $J_*$ uniquely. If $J_*=0$, the integrating factor
inequality would give a positive trace, a contradiction.
\end{proof}

\begin{corollary}\label{amplitude}
Fix $Q\le a_*<q$. Write $B(A)$ for the trace of the solution
$U_A$ of \eqref{U} with right endpoint $A$. Then
\begin{equation}\label{smallA}
 B(A)=A-\frac{Q}{q-a_*}\,A^{1+2/Q}+o(A^{1+2/Q})
                   \qquad(A\downarrow0).
\end{equation}
\end{corollary}
\begin{proof}
By \eqref{smallf} and \eqref{U},
\[
 0\le A-U_A(x)\le A^{1+2/Q}\int_x^1 t^{(1-a_*)/Q}\,dt .
\]
Thus $U_A/A\to1$ uniformly. It follows from \eqref{smallf} that
$f(U_A)/A^{Q+2}\to1$ uniformly, and averaging over $(0,x)$
preserves this uniform estimate for all $0<x\le1$.
Taking the $Q$th root in \eqref{U} yields
\[
 U_A'(x)=A^{1+2/Q}x^{(1-a_*)/Q}(1+o(1))
\]
with uniform relative error. Integration proves \eqref{smallA}.
\end{proof}

This expansion takes the limit in $\eps$ first. Its coefficient
becomes unbounded as $a_*\uparrow q$.

At the upper threshold the preceding estimate gives no rate for
$B_\eps$. The following calculation supplies that rate. Only the free
solution is needed here.

\begin{proposition}\label{upper}
Let $a=q$ for every $\eps$ and put
\begin{equation}\label{Tdef}
 \rho=\eps^{1/p},\qquad T=\log(1/\rho),\qquad
 c_\eps=\left(\frac{Q}{2T}\right)^{Q/2}.
\end{equation}
For any fixed $N>Q(Q+2)/2$, let $r_\eps=\rho T^N$. Then
\begin{equation}\label{upperas}
 w_\eps(r_\eps)\sim B_\eps\sim c_\eps,\qquad
 U(x)\sim\left(\frac{Q}{2\log(1/x)}\right)^{Q/2}
 \quad(x\downarrow0).
\end{equation}
The first equivalences are taken as $\eps\to0$.
\end{proposition}
\begin{proof}
Write $w=w_\eps$ and $\nu=2/Q$. By \eqref{freebd} and
\eqref{smallf}, $xw'\le w^{1+\nu}$. Integrating from $x$ to $1$ gives
\begin{equation}\label{lowerw}
 w(x)\ge [A^{-\nu}+\nu\log(1/x)]^{-1/\nu}.
\end{equation}
In particular, $w(x)\ge C c_\eps$ on $[r_\eps,1]$ for small $\eps$
with $C>0$ independent of $\eps$.

Consider any sequence $\eps\to0$ and $x\to0$ with $x\ge r_\eps$.
By Theorem~\ref{outer}, $w(x)\to0$ since the convergence is uniform up to zero and $U(0+)=0$. For $0<t\le1$,
\[
 0\le1-\frac{w(tx)}{w(x)}
       \le w(x)^\nu\log(1/t).
\]
Consequently, by \eqref{smallf} and dominated convergence,
$\int_0^1 f(w(tx))\,dt\sim w(x)^{Q+2}$. The equation divided by
$x$ reads
\begin{equation}\label{upEq}
 (\rho/x)^p(xw')^P+(xw')^Q=\int_0^1 f(w(tx))\,dt .
\end{equation}
The first term is at most $C T^{-Np}=o(c_\eps^{Q+2})$, by the choice
of $N$. It follows that $xw'/w^{1+\nu}\to1$ along every such sequence.

Given $\eta>0$ the ratio differs from one by at most
$\eta$ on $[r_\eps,r_0]$ once $r_0$ and then $\eps$ are sufficiently
small. Failure of this assertion would produce a contrary sequence.
Integrate
\[
 \frac{d}{dt}w(e^{-t})^{-\nu}
   =\nu\,\frac{e^{-t}w'(e^{-t})}{w(e^{-t})^{1+\nu}}
\]
from $\log(1/r_0)$ to $T-N\log T$. The initial term is bounded
by \eqref{lowerw}. Division by $T$ followed by $\eta\downarrow0$
gives $w(r_\eps)^{-\nu}/T\to\nu$.

For $x<r_\eps$ the free flux is bounded by $x f(w(r_\eps))$.
Use the first bound in \eqref{Kbound} up to $\rho$ and the second
from $\rho$ to $r_\eps$. Since $\rho^p=\eps$, this gives
\begin{align*}
 0\le w(r_\eps)-B_\eps
 &\le \frac{P}{p} f(w(r_\eps))^{1/P}
       +N f(w(r_\eps))^{1/Q}\log T\\
 &\le C\big(c_\eps^{(Q+2)/P}+c_\eps^{1+\nu}\log T\big)
 =o(c_\eps).
\end{align*}
For $U$, inequality \eqref{lowerw} passes to the limit at each
$x>0$, so $U(x)>0$. The same ratio estimate for $U(tx)/U(x)$
applies. Equation \eqref{upEq} for $U$ has only its second term
on the left. Hence $xU'/U^{1+\nu}\to1$ as $x\downarrow0$.
Integration in $t=\log(1/x)$ proves the last assertion.
\end{proof}

We now turn to the rate at which the central flux vanishes.
By \eqref{match}, the first step is to estimate the integral of
$K_\eps(x,J)$ with respect to $x$. We begin with the case
$a_\eps\to Q$, allowing $a_\eps-Q$ to change sign.
Write $L=\log(1/\eps)$.

\begin{lemma}\label{cutoff}
Suppose $a=Q+\delta$, where $\delta=\delta_\eps\to0$ with arbitrary
sign. For small $\eps$ set
\begin{equation}\label{critical}
 r_c=\eps^{1/(P+\delta)},\qquad
 R_\eps=\int_{r_c}^1 x^{-a/Q}\,dx,\qquad
 M_\eps(x)=\frac{x^{-a/Q}}{R_\eps}{\bf1}_{[r_c,1]}(x).
\end{equation}
Then $R_\eps\to\infty$ and, uniformly on bounded intervals of $j\ge0$,
\begin{equation}\label{masscrit}
 \int_0^1\big|K_\eps(x,R_\eps^{-Q}j)-j^{1/Q}M_\eps(x)\big|\,dx
 \longrightarrow0.
\end{equation}
\end{lemma}
\begin{proof}
Let $l=\log(1/r_c)$ and $\tau=r_c^{-\delta/Q}/R_\eps$. Substitution
of $x=e^{-t}$ yields
\[
 R_\eps=\int_0^l e^{\delta t/Q}\,dt,\qquad
 \tau^{-1}=\int_0^l e^{-\delta t/Q}\,dt .
\]
Both integrals diverge since $l\to\infty$ and the integrands tend
to one uniformly on every fixed bounded interval. Put $z=R_\eps^{-Q}j$
and $K=K_\eps(x,z)$. On the omitted interval, \eqref{Kbound} gives
\[
 \int_0^{r_c} K\,dx\le r_c(z/\eps)^{1/P}
                     =j^{1/P}\tau^{Q/P}.
\]
For $j>0$ and $r_c\le x\le1$ let $V=z^{1/Q}x^{-a/Q}$.
By \eqref{K} and $0\le K/V\le1$,
\[
 0\le1-\frac K V\le1-\left(\frac K V\right)^Q
 =\frac{\eps K^P}{z}
 \le\min\{1,\eps V^P/z\}.
\]
Choose $0<\alpha<\min\{1,1/(Q-P)\}$ and set
$\xi=1-\alpha(Q-P)>0$. Using $\min\{1,t\}\le t^\alpha$ and
$x=r_c y$, we obtain
\begin{align*}
 \int_{r_c}^1(V-K)\,dx
 &\le\eps^\alpha z^{\xi/Q}
               \int_{r_c}^1 x^{-a(1+P\alpha)/Q}\,dx\\
 &\le j^{\xi/Q}\tau^\xi
                \int_1^\infty y^{-a(1+P\alpha)/Q}\,dy .
\end{align*}
The last exponent in the denominator tends to $1+P\alpha>1$.
The bound tends to zero uniformly for bounded $j$. At $j=0$ both
functions in \eqref{masscrit} vanish.
\end{proof}

For $0<\gamma\le1$ define $k_{\gamma,j}(y)\ge0$ for $y,j\ge0$ by
\begin{equation}\label{kdef}
 k_{\gamma,j}^P+y^{Q+\gamma}k_{\gamma,j}^Q=j .
\end{equation}
We shall use
\begin{equation}\label{power}
 D_\gamma=\int_0^\infty k_{\gamma,1}(y)\,dy,\qquad
 m_\gamma=\frac{P(Q+\gamma)}{P+\gamma},\qquad m_0=Q.
\end{equation}

\begin{lemma}\label{powerlem}
Let $a=Q+\gamma$, $0<\gamma\le1$ fixed. For $c>0$ put
\begin{equation}\label{inner}
 \ell=(\eps c^{P-Q})^{1/(P+\gamma)},\qquad s=\ell^\gamma c^Q .
\end{equation}
Then for $j\ge0$,
\begin{equation}\label{kformula}
 K_\eps(x,sj)=\frac{c}{\ell}k_{\gamma,j}(x/\ell),\qquad
 \int_0^\infty k_{\gamma,j}(y)\,dy=D_\gamma j^{1/m_\gamma}.
\end{equation}
Furthermore,
\begin{equation}\label{Dbeta}
 D_\gamma=\frac1P\,\mathrm B\left(
       \frac{\gamma}{P(Q+\gamma)},1+\frac1{Q+\gamma}\right).
\end{equation}
\end{lemma}
\begin{proof}
The first identity follows by substitution into \eqref{K}, since
$\eps(c/\ell)^P=\ell^\gamma c^Q$. The bounds
\[
 k_{\gamma,j}(y)\le\min\{j^{1/P},j^{1/Q}y^{-1-\gamma/Q}\}
\]
give integrability and a common integrable majorant for bounded $j$.
For $j>0$ the rescaling
\[
 k_{\gamma,j}(y)
 =j^{1/P} k_{\gamma,1}\big(yj^{(Q-P)/(P(Q+\gamma))}\big)
\]
proves the integral formula. The case $j=0$ is immediate. For $0<t<1$
the set $\{y:k_{\gamma,1}(y)>t\}$ has length
$(1-t^P)^{1/(Q+\gamma)}t^{-Q/(Q+\gamma)}$. Integrate this length
from zero to one and put $z=t^P$. Euler's integral for the beta
function gives \eqref{Dbeta}.
\end{proof}

We now specify a trace scale $c_\eps$, a flux scale $s_\eps$ and a
response function $G$ for each of the following cases.
\begin{enumerate}
\item[(i)] If $a\to Q$, take $c_\eps=1$,
$s_\eps=R_\eps^{-Q}$ from \eqref{critical} and $G(b)=b^Q$.
\item[(ii)] If $a=Q+\gamma$ with $0<\gamma<1$ fixed, take
$c_\eps=1$, $\ell_\eps=\eps^{1/(P+\gamma)}$,
$s_\eps=\ell_\eps^\gamma$ and $G(b)=(b/D_\gamma)^{m_\gamma}$.
\item[(iii)] If $a=q$, take $\gamma=1$ and $c_\eps$ from
\eqref{Tdef}. Use \eqref{inner} with $c=c_\eps$ to define
$\ell_\eps$ and $s_\eps$, and take $G(b)=(b/D_1)^{m_1}$.
\end{enumerate}
In (i) we put $\gamma=0$ when referring to $m_\gamma$ or to the
limiting exponent $Q+\gamma$. In all three cases define
\begin{equation}\label{gap}
 b_\eps=\frac{B_\eps}{c_\eps},\qquad
 b_*=\lim_{\eps\to0} b_\eps,\qquad
 \Delta_\eps(d)=\frac{B_\eps-d}{c_\eps}.
\end{equation}
The corresponding energy is expressed in terms of the primitive
\[
 \Psi(b)=\int_0^bG(z)\,dz=\frac{bG(b)}{m_\gamma+1},
 \qquad b\ge0 .
\]
Here $b_*=B>0$ in (i) and (ii), while $b_*=1$ in (iii).
The distinction between $B$ and $b_*$ is essential at $a=q$.

\begin{theorem}\label{response}
In each of the cases (i)--(iii),
\begin{align}
 &\sup_{0\le d\le B_\eps}
 \left|\frac{J_\eps(d)}{s_\eps}-G(\Delta_\eps(d))\right|\to0,
 \label{Jlimit}\\
 &\sup_{0\le d\le B_\eps}
 \left|\frac{E_\eps(d)-E_\eps(B_\eps)}{s_\eps c_\eps}
                  -\Psi(\Delta_\eps(d))\right|\to0. \label{Elimit}
\end{align}
More precisely, the functions
\[
 W_\eps(t)=\frac{E_\eps((1-t)B_\eps)-E_\eps(B_\eps)}
                    {s_\eps c_\eps},\qquad 0\le t\le1,
\]
converge to $\Psi(b_*t)$ in $C^1[0,1]$.
\end{theorem}
\begin{proof}
We first show, for each fixed $M>0$, that
\begin{equation}\label{prim}
 \sup_{0\le j\le M}
 \left|\frac1{c_\eps}\int_0^1 K_\eps(x,s_\eps j)\,dx
           -G^{-1}(j)\right|\to0 .
\end{equation}
In (i) this is Lemma~\ref{cutoff} since $\int_0^1M_\eps=1$.
In (ii) and (iii) use \eqref{kformula} and the uniform integrable
majorant in its proof. Indeed $\ell_\eps\to0$ in both cases. In (iii),
\[
 \ell_\eps=\rho c_\eps^{-(Q-P)/p},\qquad
 s_\eps=\rho c_\eps^{m_1},\qquad m_1=Pq/p.
\]
For each fixed $r>0$ the normalized integral on $[r,1]$ tends to
zero uniformly for bounded $j$ in all three cases. In (i) this uses
$R_\eps\to\infty$. In (iii) the same statement holds with $r=r_\eps$
from Proposition~\ref{upper}, since
$r_\eps/\ell_\eps=T^N c_\eps^{(Q-P)/p}\to\infty$.

Write $j_\eps=J_\eps(d)/s_\eps$. In (i) and (ii) the inequality
$\int_0^1K_\eps(x,J_\eps(d))\,dx\le A$ and \eqref{prim} bound $j_\eps$
uniformly by comparison with a fixed $j$ for which $G^{-1}(j)>A$.
In (iii) the same argument needs a shorter interval. By
\eqref{maincompare} and Proposition~\ref{upper},
\[
 \frac1{c_\eps}\int_0^{r_\eps}K_\eps(x,J_\eps(d))\,dx
 \le\frac{w_\eps(r_\eps)}{c_\eps}\to1 .
\]
Since \eqref{prim} holds with this upper endpoint, any fixed
$j$ with $G^{-1}(j)>1$ bounds $j_\eps$ for small $\eps$.

Apply \eqref{match}. In (i) and (ii) the tail for fixed $r$ tends
to zero, while $w_\eps(r)-B_\eps\to U(r)-B$, which tends to zero
with $r$. In (iii) choose $r=r_\eps$. Both terms on the right of
\eqref{match} are $o(c_\eps)$ by the tail estimate and
\eqref{upperas}. In particular, uniformly over the admissible traces,
\begin{equation}\label{strongmatch}
 \big\|u_{\eps,d}'-w_\eps'-K_\eps(\cdot,J_\eps(d))\big\|_{L^1(I)}
 =o(c_\eps).
\end{equation}
Here we used the sign of the difference in \eqref{maincompare}.
By \eqref{prim}, $G^{-1}(j_\eps)-\Delta_\eps(d)\to0$ uniformly.
Continuity of $G$ on compact intervals proves \eqref{Jlimit}.

By \eqref{Eder}, $W_\eps(0)=0$ and
$W_\eps'(t)=b_\eps J_\eps((1-t)B_\eps)/s_\eps$.
The latter converges uniformly to $b_*G(b_*t)$, proving the
$C^1$ assertion. Uniform continuity of $\Psi$ on bounded intervals
then gives \eqref{Elimit}.
\end{proof}

The estimate \eqref{Jlimit} is an absolute error estimate after
division by $s_\eps$. At $d=B_\eps$ both terms vanish identically.
A relative equivalent follows when the normalized difference of
traces stays bounded away from zero. In particular,
\begin{align}
 J_\eps(0)&\sim s_\eps G(b_*),\notag\\
 \mathcal E_\eps(v_\eps)-2E_\eps(B_\eps)
          &\sim 2s_\eps c_\eps\Psi(b_*). \label{fullcost}
\end{align}
At $a=Q$ the energy difference is equivalent to
$2P^QB^q/(qL^Q)$. At $a=q$, the first of these formulas reads
\begin{equation}\label{endpointJ}
 J_\eps(0)\sim D_1^{-m_1}\eps^{1/p}
        \left(\frac{pQ}{2L}\right)^{Qm_1/2}.
\end{equation}

\begin{corollary}\label{paths}
Let $a=Q+\delta_\eps\to Q$. If $\delta_\eps L\to h\in\R$, then
\begin{equation}\label{critconst}
 J_\eps(0)\sim \left(\frac{B}{L C_h}\right)^Q,\qquad
 C_h=\int_0^{1/P}e^{ht/Q}\,dt .
\end{equation}
If $\theta\downarrow0$ and $\theta L\to\infty$, then
\begin{equation}\label{outside}
 J_\eps(0)\sim
 \begin{cases}
 (B\theta/Q)^Q,& a=Q-\theta,\\
 (B\theta/Q)^Q\eps^{\theta/(P+\theta)},& a=Q+\theta .
 \end{cases}
\end{equation}
\end{corollary}
\begin{proof}
By \eqref{critical},
\[
 R_\eps=L\int_0^{1/(P+\delta_\eps)}
       \exp(\delta_\eps Lt/Q)\,dt .
\]
This proves \eqref{critconst} by bounded convergence.
For $\delta=\delta_\eps\ne0$ the same integral equals
$Q\{\exp(\delta L/[Q(P+\delta)])-1\}/\delta$. Substitution in
\eqref{fullcost} gives both alternatives in \eqref{outside}.
\end{proof}

For example, when $p=2$ and $q=3$, $C_h=2(e^{h/2}-1)/h$ for $h\ne0$
and $C_0=1$. With $a=2+L^{-1/2}\sin L$, the factor
$(a-2)L$ has no limit. On sequences with $\sin L=1$ and $\sin L=-1$,
respectively, \eqref{outside} gives
\[
 J_\eps(0)\sim\frac{B^2}{4L}
   \exp\left(-\frac{\sqrt L}{1+L^{-1/2}}\right)
 \quad\text{and}\quad
 J_\eps(0)\sim\frac{B^2}{4L}.
\]
At the zeros of $\sin L$ one has $J_\eps(0)\sim B^2/L^2$.
The single expression $B^2/R_\eps^2$ remains valid throughout.

The amplitude of the critical law can also be read from
Corollary~\ref{amplitude}. At $a=Q$ with general $p,q$, let the
right endpoint value $A$ tend to zero after taking the flux limit.
Then
\[
 \lim_{\eps\to0}L^Q J_\eps(0)=P^Q B(A)^Q
    =P^Q A^Q\big(1-Q^2 A^{2/Q}+o(A^{2/Q})\big).
\]
The first correction measures the effect of absorption on this
coefficient.

The limiting equation describes the solution on compact subsets
of $(0,1]$. To recover the part lost at zero we compare each state
with the free solution at the same value of $\eps$.

\begin{theorem}\label{profiles}
In the three regimes of Theorem~\ref{response} define, for $b\ge0$,
\[
 Z_\eps(x,b)=
 \begin{cases}
 bM_\eps(x),&\text{in (i)},\\
 \ell_\eps^{-1}k_{\gamma,G(b)}(x/\ell_\eps),&\text{in (ii) and (iii)} .
 \end{cases}
\]
Then
\begin{equation}\label{globalprof}
 \sup_{0\le d\le B_\eps}
 \left\|\frac{u_{\eps,d}-w_\eps}{c_\eps}
       +\int_{\cdot}^{1}Z_\eps(y,\Delta_\eps(d))\,dy\right\|_{W^{1,1}(I)}
 \longrightarrow0.
\end{equation}
In (i) and (ii) one may replace $w_\eps$ by $U$.
\end{theorem}
\begin{proof}
In (i), \eqref{masscrit} with $j=J_\eps(d)/s_\eps$ and
\eqref{Jlimit} give
\[
 \left\|c_\eps^{-1}K_\eps(\cdot,J_\eps(d))
                  -Z_\eps(\cdot,\Delta_\eps(d))\right\|_1=o(1)
\]
uniformly, because $M_\eps$ has unit mass. In (ii) and (iii) use
\eqref{kformula}. Monotonicity in $j$ yields
\[
 \int_0^\infty |k_{\gamma,j}(y)-k_{\gamma,i}(y)|\,dy
       =D_\gamma|j^{1/m_\gamma}-i^{1/m_\gamma}|.
\]
Choosing $i=G(\Delta_\eps(d))$ proves the same $L^1$ estimate.
Now \eqref{strongmatch} gives convergence of the derivative in
\eqref{globalprof}. The expression vanishes at one, so the derivative
bound also controls its supremum norm.

In (i) and (ii), \eqref{freebd} provides an integrable majorant
independent of $\eps$ near zero. Hence $w_\eps'\to U'$ in $L^1(I)$
by local convergence and domination. The assertion follows from
$c_\eps=1$ and the common right endpoint.
\end{proof}

\begin{corollary}\label{localprof}
Assume $0\le d_\eps\le B_\eps$ and $d_\eps/c_\eps\to d_0$.
In (i), if $\delta_\eps=a-Q$ and $\delta_\eps L\to h\in\R$, then for every $t>0$,
\begin{equation}\label{logprof}
 u_{\eps,d_\eps}(e^{-Lt})\to
 d_0+\frac{B-d_0}{C_h}
       \int_t^\infty {\bf1}_{(0,1/P)}(z)e^{hz/Q}\,dz .
\end{equation}
In (ii) and (iii), put $j_0=G(b_*-d_0)$. Uniformly for $y$ in
bounded subsets of $[0,\infty)$,
\begin{equation}\label{powprof}
 \frac{u_{\eps,d_\eps}(\ell_\eps y)}{c_\eps}
        \to d_0+\int_0^y k_{\gamma,j_0}(z)\,dz .
\end{equation}
\end{corollary}
\begin{proof}
In (i) integrate the derivative from zero to $e^{-Lt}$.
The free increment vanishes by \eqref{freebd}. In the integral of
$M_\eps$ the substitution $x=e^{-Lz}$ gives the integral from
$t$ to $1/(P+\delta_\eps)$, interpreted as zero if the upper limit is smaller,
with density $Le^{(a-Q)Lz/Q}/R_\eps$. This proves \eqref{logprof}.
In (ii), the free increment up to $\ell_\eps y$ again vanishes
uniformly on compact sets. In (iii), for any fixed $Y>0$ we have
$\ell_\eps Y<r_\eps$ eventually. Proposition~\ref{upper} bounds the
free increment by $o(c_\eps)$. The derivative estimate in
\eqref{globalprof} and the integral continuity of $k_{\gamma,j}$
now give \eqref{powprof}.
\end{proof}

\section{Energy estimates}\label{cost}

We first examine the energy of the odd solution near the origin.
When the limiting solution has a jump, its distributional derivative
has an atom there. The following result shows that the gradient
energy has no such concentration.

\begin{proposition}\label{jump}
Suppose $a_\eps\to a_*\ge Q$ with $a_*<\infty$. For the odd
minimizers, the following limits hold as finite measures on $[-1,1]$,
when tested against continuous functions.
\begin{align}
 v_\eps'\,dx&\ \rightharpoonup\
       U'(|x|)\,dx+2B\,\delta_0, \label{jumpmeasure}\\
 \big(\eps|v_\eps'|^p+|x|^a|v_\eps'|^q\big)\,dx
   &\ \rightharpoonup\ |x|^{a_*}U'(|x|)^q\,dx .\label{energymeasure}
\end{align}
In particular the derivative has a nonzero limiting atom precisely
for $Q\le a_*<q$, while the gradient energy has none.
\end{proposition}
\begin{proof}
Put $v_0(x)=\operatorname{sgn}(x)U(|x|)$ for $x\ne0$ and $v_0(0)=0$.
For a $C^1$ test function $\varphi$, integration by parts and bounded
convergence give
\[
 \lim_{\eps\to0}\int_{-1}^1\varphi v_\eps'\,dx
  =A(\varphi(1)+\varphi(-1))-\int_{-1}^1\varphi'v_0\,dx .
\]
Integration on the two open halves with one-sided traces $\pm B$
proves \eqref{jumpmeasure}. Indeed $U'$ is integrable with integral
$A-B$ by monotonicity and local regularity. The masses of the positive
derivative measures equal $2A$, so uniform approximation extends the
identity to continuous tests.

For \eqref{energymeasure} it suffices to work on $(0,1)$. With
$u=u_{\eps,0}$ the density equals $H_u u'$. Thus
\[
 0\le\int_0^r H_u u'\,dx\le A\big(J_\eps(0)+rf(A)\big).
\]
The upper limit vanishes as $r\downarrow0$ after $\eps\to0$.
On each $[r,1]$ the density converges uniformly, and the limiting
density is bounded by $xf(A)U'(x)$. This proves the claim.
\end{proof}

The same estimate shows that $\eps\int_{-1}^1|v_\eps'|^p\,dx\to0$.
Since $F(v_\eps)\to F(v_0)$ in $L^1$, it follows that
\[
 \mathcal E_\eps(v_\eps)\to
  2\int_0^1\left(\frac{x^{a_*}}q U'(x)^q+F(U(x))\right)\,dx .
\]
To determine the leading cost of continuity in \eqref{introCost},
we compare the energy densities of the constrained and free minimizers.

Fix $0\le d\le B_\eps$ and write $u=u_{\eps,d}$ and $w=w_\eps$.
For $t\ge0$ let
\[
 V_p(x,t)=\frac{\eps}{p}t^p,\qquad
 V_q(x,t)=\frac{x^a}{q}t^q .
\]
We subtract the first variation at $w$ from the difference of the
densities. The resulting relative energies are
\begin{align}
 D_{i,\eps}(x)&=V_i(x,u')-V_i(x,w')
      -\partial_t V_i(x,w')(u'-w'),\quad i=p,q, \notag\\
 D_{F,\eps}(x)&=F(u)-F(w)-f(w)(u-w). \label{reldef}
\end{align}
They are nonnegative by convexity. Since $u-w$ vanishes at $1$,
the free boundary condition allows us to use it in \eqref{weak}
for $w$. Consequently
\begin{equation}\label{relid}
 \int_0^1(D_{p,\eps}+D_{q,\eps}+D_{F,\eps})\,dx
             =E_\eps(d)-E_\eps(B_\eps).
\end{equation}

\begin{theorem}\label{split}
Assume one of the cases (i)--(iii) of Theorem~\ref{response} and
$\Delta_\eps(d_\eps)\to b$ with $0\le d_\eps\le B_\eps$.
In the space of finite measures on $[0,1]$,
\begin{align}
 \frac{D_{p,\eps}}{s_\eps c_\eps}\,dx
       &\ \rightharpoonup\ \frac{\gamma}{P+\gamma}\Psi(b)\delta_0,
       \label{pShare}\\
 \frac{D_{q,\eps}}{s_\eps c_\eps}\,dx
       &\ \rightharpoonup\ \frac{P}{P+\gamma}\Psi(b)\delta_0,
       \label{qShare}\\
 \frac1{s_\eps c_\eps}\int_0^1D_{F,\eps}\,dx&\longrightarrow0 .
       \label{fShare}
\end{align}
Here $\gamma=0$ for every path $a\to Q$, and $\gamma=1$ at $a=q$.
\end{theorem}
\begin{proof}
Set $J=J_\eps(d_\eps)$, $K=K_\eps(\cdot,J)$ and $z=u'-w'$.
By \eqref{maincompare} and \eqref{strongmatch},
$0\le z\le K$ and $\int_0^1(K-z)\,dx=o(c_\eps)$. For $i=p,q$,
\[
 D_{i,\eps}
   =\int_0^z\big(\partial_t V_i(x,w'+t)
                         -\partial_t V_i(x,w')\big)\,dt
   \ge V_i(x,z).
\]
Indeed $i-1\ge1$ and $w'\ge0$. Put $V=V_p+V_q$. Since
$\partial_t V(x,K)=J$ and $J=O(s_\eps)$,
\begin{equation}\label{squeeze}
 0\le\int_0^1\big(V(x,K)-V(x,z)\big)\,dx
       \le J\int_0^1(K-z)\,dx=o(s_\eps c_\eps).
\end{equation}

The areas under an increasing function and its inverse fill the
rectangle with sides $K$ and $J$. Thus for each $x$,
\[
 V(x,K)=JK-\int_0^J K_\eps(x,y)\,dy .
\]
Let $j=G(b)$. By \eqref{Jlimit}, $J/s_\eps\to j$.
Integrate in $x$, put $y=s_\eps t$, and use \eqref{prim} on a fixed
bounded interval containing all these ratios. We obtain
\begin{equation}\label{area}
 \frac{\int_0^1 V(x,K)\,dx}{s_\eps c_\eps}
    \longrightarrow jb-\int_0^jG^{-1}(t)\,dt=\Psi(b).
\end{equation}
By \eqref{Elimit} and \eqref{relid} this is also the limit of the
scaled sum of all three relative energies. In view of \eqref{squeeze},
the nonnegative remainders $D_{i,\eps}-V_i(x,z)$ and $D_{F,\eps}$
each have integral $o(s_\eps c_\eps)$. In particular \eqref{fShare}
holds and
\begin{equation}\label{approxV}
 \|D_{i,\eps}-V_i(\cdot,K)\|_1=o(s_\eps c_\eps),\qquad i=p,q.
\end{equation}

Write $X_\eps,Y_\eps$ for the integrals of $V_p(x,K),V_q(x,K)$,
respectively, divided by $s_\eps c_\eps$. Equation \eqref{area} and
the identity $pV_p(x,K)+qV_q(x,K)=JK$ imply
\[
 X_\eps+Y_\eps\to\Psi(b),\qquad
 pX_\eps+qY_\eps\to jb=(1+m_\gamma)\Psi(b).
\]
Subtracting the second relation from $q$ times the first gives
$(q-p)X_\eps\to(Q-m_\gamma)\Psi(b)$.
Since $(Q-m_\gamma)/(q-p)=\gamma/(P+\gamma)$, these equations
give the two masses in \eqref{pShare} and \eqref{qShare}.
For fixed $r>0$, the integral of $JK$ over $[r,1]$ is $o(s_\eps
c_\eps)$ by the tail estimate following \eqref{prim}.
Together with \eqref{approxV} this proves concentration at zero.
\end{proof}

At $a=Q$ the lower power fixes the scale $r_c$ in \eqref{critical}
even though its relative energy is of smaller order. At $a=q$ the
two fractions are $1/p$ and $(p-1)/p$. The conclusion concerns the
relative densities in \eqref{reldef}. For instance, $F(u)-F(w)\le0$ by comparison,
whereas $D_{F,\eps}\ge0$. Both uncorrected differences of the
gradient densities are nonnegative by \eqref{maincompare}.

We finally allow a jump at the center and add a spring energy
$k_\eps |v(0+)-v(0-)|^2/2$, with $k_\eps>0$, to the sum of the
energies on the two halves. The admissible space is the product
of the two half-interval spaces, with the original outer values.

\begin{corollary}\label{spring}
In cases (i)--(iii) the minimizer with the spring is unique and
has traces $\pm d_\eps$, with $0\le d_\eps\le B_\eps$ on the
positive side. Let $\mathcal M_\eps$ denote its energy including
the spring. If $k_\eps c_\eps/s_\eps\to\kappa<\infty$, then
$d_\eps/c_\eps\to t_\kappa$, where $t_\kappa$ is the unique root
in $[0,b_*]$ of
\begin{equation}\label{eqspring}
 G(b_*-t_\kappa)=2\kappa t_\kappa .
\end{equation}
Moreover,
\begin{equation}\label{enspring}
 \frac{\mathcal M_\eps-2E_\eps(B_\eps)}{2s_\eps c_\eps}
    \longrightarrow\Psi(b_*-t_\kappa)+\kappa t_\kappa^2 .
\end{equation}
If $k_\eps c_\eps/s_\eps\to\infty$, then $d_\eps/c_\eps\to0$
and the limit in \eqref{enspring} is $\Psi(b_*)$.
\end{corollary}
\begin{proof}
The direct method applies as in Theorem~\ref{exist}, since traces
converge along the uniformly convergent subsequences on each half.
Strict convexity and reflection give uniqueness and oddness. Hence
\[
 \mathcal M_\eps=\min_{d\in\R}\big(2E_\eps(d)+2k_\eps d^2\big).
\]
By \eqref{Eder} the derivative is negative at $0$ and positive at
$B_\eps$. The minimizing trace satisfies
$J_\eps(d_\eps)=2k_\eps d_\eps$. For a finite limiting ratio,
\eqref{Jlimit} gives \eqref{eqspring} at every cluster point of
$d_\eps/c_\eps$. The left side is strictly decreasing and the
right side nondecreasing, with the required endpoint inequalities.
This proves convergence, and \eqref{Elimit} gives \eqref{enspring}.
For a divergent ratio $\lambda_\eps=k_\eps c_\eps/s_\eps$, the
stationary equation gives $d_\eps/c_\eps=O(1/\lambda_\eps)$.
Thus $\lambda_\eps(d_\eps/c_\eps)^2\to0$ and \eqref{Elimit}
again gives the energy limit.
\end{proof}

To conclude, the exponent $q-1$ determines when the central flux vanishes. The
exponent $q$ determines when the two limiting traces agree again.
Between them a jump can persist even though the energy of imposing
continuity tends to zero. Its leading cost is recovered by varying
the central value and integrating the corresponding flux. The two
gradient terms share this cost in proportions that depend on the
limiting weight exponent.

The endpoint formula \eqref{endpointJ} uses the behavior of
the absorption at zero. For paths approaching $q$ with $a_\eps\ne q$,
the rescaled equation \eqref{upEq} acquires a factor $x^{a_\eps-q}$
in its second term. A uniform flux formula in that regime, and the
rate for fixed $a>q$, remain open in the present analysis.

\section*{Declarations}
\noindent\textbf{Author contributions.} All four authors contributed
equally to this work.

\noindent\textbf{Competing interests.} The authors declare no
competing interests.

\noindent\textbf{Data availability.} No datasets were generated or
analyzed in this theoretical study.

\section*{Acknowledgments}
The authors received no funding for this work.

\end{document}